\documentclass[12pt]{article}
\usepackage{times}
\usepackage{amsmath,amsthm,amssymb,mathtools}
\usepackage[colorlinks,
            linkcolor=red,
            anchorcolor=blue,
            citecolor=magenta
            ]{hyperref}
\usepackage[numbers,sort&compress]{natbib}
\numberwithin{equation}{section}
\newtheorem{theorem}{Theorem}[section]
\newtheorem{lemma}{Lemma}[section]

\newtheorem{corollary}{Corollary}[section]
\theoremstyle{definition}
\newtheorem{definition}{Definition}[section]
\theoremstyle{plain}
\newtheorem{remark}{Remark}[section]

\makeatletter
\renewcommand{\@maketitle}{%
  \newpage
  \null
  \vskip 2em%
  \begin{center}%
    {\normalsize\bfseries\MakeUppercase{\@title}\par}%
    \vskip 2em%
    {\footnotesize\MakeUppercase{\@author}\par}%
    \vskip 1.5em%
  \end{center}%
  \par\vskip 1.5em}
\renewcommand{\section}{\@startsection{section}{1}{\z@}%
  {-3.5ex \@plus -1ex \@minus -.2ex}%
  {2.3ex \@plus .2ex}%
  {\normalfont\normalsize\centering\scshape}}
\let\original@seccntformat\@seccntformat
\renewcommand{\@seccntformat}[1]{\ifnum\pdfstrcmp{#1}{section}=0 \csname the#1\endcsname.\quad\else\original@seccntformat{#1}\fi}
\makeatother

\renewenvironment{abstract}{%
  \par\begingroup\fontfamily{ptm}\selectfont\footnotesize
  \list{}{\leftmargin=3pc\rightmargin=3pc
    \listparindent=\parindent\itemindent=0pt
    \parsep=0pt\topsep=0pt}%
  \item\relax{\scshape Abstract.}\enspace\ignorespaces
}{%
  \par\endlist\endgroup\vskip 2em
}

\usepackage{fancyhdr}
\fancypagestyle{reference}{%
  \fancyhf{}%
  \fancyhead[L]{\footnotesize\normalfont\ifodd\value{page}\else\thepage\fi}%
  \fancyhead[C]{\footnotesize\normalfont
    \ifodd\value{page}%
      ORBITAL STABILITY OF PERIODIC DP PEAKONS%
    \else
      Y. LIU, W. LUO, J. WANG, AND Z. YIN%
    \fi}%
  \fancyhead[R]{\footnotesize\normalfont\ifodd\value{page}\thepage\fi}%
}
\makeatletter
\renewcommand{\subsection}{\@startsection{subsection}{2}{\z@}%
  {-3.25ex\@plus -1ex\@minus -.2ex}%
  {-1em}%
  {\normalfont\normalsize\bfseries}}
\renewcommand{\@seccntformat}[1]{\csname the#1\endcsname.\quad}
\makeatother

\begin{document}
\title{Orbital Stability of Periodic Peakons for the Degasperis--Procesi Equation}

\author{Yue Liu, Wei Luo, Jun Wang, Zhaoyang Yin}

	\date{}

	\date{}

	\maketitle

\begin{abstract} We study the orbital stability of periodic peakons for the
Degasperis--Procesi equation. Using the conserved momentum mass to fix
the amplitude of a comparison peakon, we derive an energy inequality
for profiles with nonnegative momentum. This inequality, together with
conservation of the quadratic energy and continuity of the momentum
mass with respect to the periodic $L^2$ norm, yields a quantitative
orbital stability estimate in a norm equivalent to the
$L^2$ norm for global weak solutions whose momentum is a nonnegative
finite Radon measure. The same conserved quantities also yield orbital stability in $H^1$ under the same initial
smallness condition. 

\end{abstract}

{\normalsize
\noindent\textit{Keywords\textup{:}} Degasperis--Procesi equation, orbital stability, periodic peakons

\noindent\textit{AMS Subject Classification \textup{(2020):}} 35B35, 35Q35, 35C08
\par}
\begingroup
\hypersetup{linkcolor=black}
\setcounter{tocdepth}{1}
\makeatletter
\renewcommand{\numberline}[1]{\hb@xt@2em{#1.\hfil}}
\renewcommand{\l@section}[2]{%
  \par\noindent\begingroup
  \normalfont\normalsize
  \leftskip=1em\rightskip=1em
  \parfillskip=0pt
  \leavevmode #1\nobreak\hfill\nobreak\hb@xt@\@pnumwidth{\hss #2}\par
  \endgroup}
\makeatother
\tableofcontents
\endgroup
\bigskip

\section{Introduction}\label{sec:introduction}
In this paper, we study orbital stability of periodic peakons for the Degasperis--Procesi (DP) equation on the unit circle $\mathbb T=\mathbb R/\mathbb Z$:
\begin{equation}\label{DP}
 m_t+um_x+3u_xm=0,\qquad m=(1-\partial_x^2)u,
\end{equation}
where $u=u(t,x)$ is the horizontal fluid velocity, $t\geq0$ is time, $x\in\mathbb T$ is the spatial variable, and $m$ is the momentum density. The equivalent nonlocal formulation is
 \begin{equation*}
 u_t+uu_x+\partial_x(1-\partial_x^2)^{-1}\left(\dfrac{3}{2}u^2\right)=0.
\end{equation*}
The DP equation was introduced by Degasperis and Procesi \cite{DP} in a classification of asymptotically integrable equations. Like the Camassa--Holm (CH) equation \cite{CamassaHolm}, it arises in the modelling of shallow water waves; the relation between these equations and their shallow water approximations is discussed in \cite{DullinGottwaldHolm,ConstantinLannes}. Degasperis, Holm, and Hone \cite{DHH} established its integrability by constructing a Lax pair and relating it to a negative flow of the Kaup--Kupershmidt hierarchy. They also proposed the formal bi-Hamiltonian representation on the line
\begin{equation*}
 m_t=-\dfrac16B_0\dfrac{\delta E_3}{\delta m}
     =-\dfrac92B_1\dfrac{\delta E_1}{\delta m},
\end{equation*}
where
\begin{equation*}
\begin{aligned}
 B_0&=\partial_x(1-\partial_x^2)(4-\partial_x^2),\\
 B_1&=m^{\frac{2}{3}}\partial_xm^{\frac{1}{3}}(\partial_x-\partial_x^3)^{-1}
       m^{\frac{1}{3}}\partial_xm^{\frac{2}{3}},
\end{aligned}
\end{equation*}
$E_1$ and $E_3$ denote conserved quantities. The CH equation admits the bi-Hamiltonian representation \cite{CamassaHolm}
\begin{equation*}
 m_t=-\dfrac12(m\partial_x+\partial_xm)\dfrac{\delta F_2}{\delta m}
     =-\dfrac12\partial_x(1-\partial_x^2)\dfrac{\delta F_3}{\delta m},
\end{equation*}
where $F_2$ and $F_3$ are conserved quantities, and
$(m\partial_x+\partial_xm)f=mf_x+(mf)_x$.

Both equations possess infinitely many conservation laws. For the periodic DP equation, three of these are
\begin{equation}\label{intro-invariants}
 E_1(u)=\int_{\mathbb T}m\,dx,\qquad
 E_2(u)=\int_{\mathbb T}mv\,dx,
\end{equation}
and $E_3(u)=\int_{\mathbb T}u^3\,dx$, where
$v=(4-\partial_x^2)^{-1}u$. The corresponding conserved quantities for the
Camassa--Holm equation are
\begin{equation*}
\begin{aligned}
F_1(u)&=\int_{\mathbb T}m\,dx,\qquad
F_2(u)=\int_{\mathbb T}(u^2+u_x^2)\,dx,\\
F_3(u)&=\int_{\mathbb T}(u^3+uu_x^2)\,dx.
\end{aligned}
\end{equation*}

\subsection{Peakons.}\label{subsec:peakons}
The Cauchy problem for the DP equation has been studied in both the line and periodic settings. Global existence, wave breaking, and shock formation on the line
were studied in \cite{LiuYin,EscherLiuYin,LundmarkShock}. The periodic
Cauchy problem and wave breaking were studied in \cite{ELY,GuoGaoLiuDP},
and periodic weak and entropy solutions were investigated in
\cite{Yin2004,CocliteKarlsen}.
If $u_0\in H^s(\mathbb T)$ with $s>\frac32$ and
$m_0=(1-\partial_x^2)u_0\geq 0$, the periodic Cauchy problem admits a
unique global strong solution \cite{Yin2004}. The same reference
establishes the existence and uniqueness of a global weak solution in
$H^1(\mathbb T)$ for initial data $u_0\in H^1(\mathbb T)$ whose initial
momentum $m_0$ is a nonnegative finite Radon measure on $\mathbb T$.

 The DP equation also admits peaked traveling waves. On the line, a single
peakon of speed $c>0$ has the form $u(t,x)=ce^{-|x-ct|}$.
In the periodic setting, the corresponding profile is given by the Green
function of $1-\partial_x^2$, which we now recall.
The periodic Green function of $1-\partial_x^2$ is
\begin{align}\label{Green}
 G(x)
 =\dfrac{\cosh(x-\lfloor x\rfloor-\dfrac12)}{2\sinh(\dfrac12)},
 \qquad (1-\partial_x^2)G=\delta_0,
\end{align}
where $\lfloor x\rfloor$ denotes the integer part of $x$ and $\delta_0$ is the unit Dirac measure at the origin of $\mathbb T$. For any test function $f\in C^\infty(\mathbb T)$, we have $\langle\delta_0,f\rangle=f(0)$, where $\langle\cdot,\cdot\rangle$ denotes the pairing between distributions and test functions on $\mathbb T$. The periodic peakon of speed $c>0$ is
\begin{equation}\label{periodicpeakon}
 u(t,x)=c\phi(x-ct)=c\dfrac{G(x-ct)}{G(0)},
\end{equation}
where $\phi=\dfrac{G}{G(0)}$ has unit crest height.
Its momentum is $\dfrac{c\delta_{ct}}{G(0)}$, where $\delta_{ct}$ is the unit Dirac measure at the peak position $ct$ modulo $1$ on $\mathbb T$, so $\langle\delta_{ct},f\rangle=f(ct)$ for every $f\in C^\infty(\mathbb T)$. Thus its momentum mass
is $\dfrac{c}{G(0)}$, while its speed and crest height are both $c$. We denote the translation orbit of $c\phi$ by
\begin{equation}\label{peakonorbit}
 \mathcal O_c=\{c\phi(\cdot-q):q\in\mathbb T\}.
\end{equation}

Besides single peakons, the DP equation admits multipeakon solutions.
On the line, these take the form
\[
 u(t,x)=\sum_{j=1}^Na_j(t)e^{-|x-q_j(t)|},\qquad
 m(t)=2\sum_{j=1}^Na_j(t)\delta_{q_j(t)},
\]
where $a_j(t)$ and $q_j(t)$ are the amplitude and position of the $j$th peak
at time $t$. In the system below, $k$ runs over all $N$ peaks.
On any time interval on which the positions are distinct, the parameters
satisfy
\[
\begin{aligned}
 \dot q_j&=\sum_{k=1}^N a_k e^{-|q_j-q_k|},\\
 \dot a_j&=2a_j\sum_{k=1}^N a_k\operatorname{sgn}(q_j-q_k)e^{-|q_j-q_k|},
 \qquad j=1,\ldots,N,
\end{aligned}
\]
where $\operatorname{sgn}(0)=0$.
Their dynamics and inverse spectral solution were studied in
\cite{DHH,LundmarkSzmigielski,LundmarkCubic}.
In the periodic setting, the exponential profile is replaced by $G$, and
multipeakon solutions are sums of translates of this periodic Green function.=
With the unit height profile $\phi=\frac{G}{G(0)}$, the corresponding formulas on
$\mathbb T$ are
\[
 u(t,x)=\sum_{j=1}^N a_j(t)\phi(x-q_j(t)),\qquad
 m(t)=\dfrac{1}{G(0)}\sum_{j=1}^N a_j(t)\delta_{q_j(t)}.
\]
The positions $q_j(t)$ are taken modulo $1$.
For distinct positions, the amplitudes and positions satisfy
\[
\begin{aligned}
 \dot q_j&=\sum_{k=1}^N a_k\phi(q_j-q_k),\\
 \dot a_j&=-2a_j\sum_{k=1}^N a_k\phi'(q_j-q_k),
 \qquad j=1,\ldots,N,
\end{aligned}
\]
where $\phi'(0)=0$.

The main purpose  of the present paper is to establish the orbital stability of the single periodic peakon given by \eqref{periodicpeakon}.

\subsection{Main result.} \label{subsec:mainresults}
Before stating our results,
we introduce the natural function space setting for our initial data. The space $X$ is $L^2(\mathbb T)$ equipped
with the inner product and norm
\begin{equation}\label{Xnorm}
 \langle u,w\rangle_X=\int_{\mathbb T}u(1-\partial_x^2)
 (4-\partial_x^2)^{-1}w\,dx,\qquad
 \|u\|_X^2=\langle u,u\rangle_X.
\end{equation}
The operator in \eqref{Xnorm} has a bounded, strictly positive Fourier
multiplier, so this inner product is well defined on $L^2(\mathbb T)$.  Define
\begin{equation}\label{Yspace}
 Y:=\{u\in X:m=u-u_{xx}\in\mathcal M(\mathbb T)\},
\end{equation}
where $\mathcal M(\mathbb T)$ denotes the set of Radon measures with bounded
total variation. We denote by $Y_+\subset Y$ the closed subspace
\[
 Y_+=\{u\in Y: m = u-u_{xx}\in\mathcal M_+(\mathbb T)\},\      Y_+\hookrightarrow W^{1,\infty}\hookrightarrow H^1 ,
\]
where $\mathcal M_+(\mathbb T)$ is the set of nonnegative finite Radon
measures on $\mathbb T$. For $u\in Y_+$, integrating $m=u-u_{xx}$ over $\mathbb T$ gives
\[
 E_1(u)=\int_{\mathbb T}dm
 =\int_{\mathbb T}u\,dx-\int_{\mathbb T}u_{xx}\,dx
 =\int_{\mathbb T}u\,dx,
\]
since $\int_{\mathbb T}u_{xx}\,dx=0$ by periodicity, with the integral understood in the distributional sense. Thus the first conserved quantity in \eqref{intro-invariants} is the spatial integral of $u$. The second satisfies
\[
 E_2(u)=\int_{\mathbb T}(4-\partial_x^2)^{-1}u\,dm=\|u\|_X^2.
\]

For a profile $u$, write $M_u=E_1(u)$. For a solution with initial profile $u_0\in Y_+$ that conserves $E_1$, we have
\begin{equation}\label{initialmass}
M_{u(t)}=E_1(u(t))=E_1(u_0)=M_{u_0}.
\end{equation}
Our main result is the following orbital stability theorem.

\begin{theorem}[Orbital stability in $X$]\label{mainstabilitysummary}
Let $c\phi$ be the periodic peakon defined in \eqref{periodicpeakon},
with speed $c>0$, and let $u$ be a global weak solution of \eqref{DP} in
the sense of Definition~\ref{weakclass}, with $u(0)=u_0\in Y_+$. Set
$\delta=\operatorname{dist}_X(u_0,\mathcal O_c)$, where
$\mathcal O_c$ is defined in \eqref{peakonorbit}. If $\delta\leq 1$,
then there is a constant $C_c>0$, depending only on $c$ and the
periodic kernel, such that
\[
 \sup_{t\geq 0}\|u(t)-c\phi(\cdot-q(t))\|_X
 \leq C_c\delta^{1/2},
\]
where, for each $t$, $q(t)$ is any maximum point of
$v(t)=(4-\partial_x^2)^{-1}u(t)$.
\end{theorem}

\begin{corollary}[Orbital stability in $H^1$]\label{h1orbitalstability}
Fix $c>0$ and let $u$ be a global weak solution of \eqref{DP} in the
sense of Definition~\ref{weakclass}, with $u(0)=u_0\in Y_+\hookrightarrow H^1$. Set
$\delta=\operatorname{dist}_X(u_0,\mathcal O_c)$, where $\mathcal O_c$
is defined in \eqref{peakonorbit}. There exist constants $\delta_c>0$
and $C_c>0$ such that, if $\delta\leq\delta_c$, then
\[
 \sup_{t\geq0}\|u(t)-c\phi(\cdot-q(t))\|_{H^1(\mathbb T)}
 \leq C_c\delta^{1/4},
\]
for every choice of the maximum point $q(t)$ of
$v(t)=(4-\partial_x^2)^{-1}u(t)$ at each time. In particular, no
smallness assumption in $H^1(\mathbb T)$ is required.
\end{corollary}

\begin{remark}\label{momentumparamremark}
For every $p>0$, the profile $pG$ generates the periodic peakon weak solution
\[
 u(t,x)=pG\bigl(x-pG(0)t-q_0\bigr),\qquad q_0\in\mathbb T,
\]
where $p$ is the momentum mass and $pG(0)$ is the wave speed. Taking
$c=pG(0)$ gives $pG=c\phi$. Thus Theorem~\ref{mainstabilitysummary}
implies stability of the translation orbit
\[
 \mathcal O_p=\{pG(\cdot-q):q\in\mathbb T\}
\]
in $X$ along every global weak solution: if the initial value is sufficiently close to
$\mathcal O_p$, then the solution remains close to $\mathcal O_p$ for all
$t\geq0$, with the translation allowed to depend on time. For fixed $q\in\mathbb T$, the profile $pG(\cdot-q)$ is not a stationary
solution. Its translation orbit $\mathcal O_p$, however, is invariant under
the evolution and is orbitally stable in $X$.
\end{remark}

\begin{remark} \label{conclusionremark}
The theorem establishes orbital stability for conservative weak solutions
with nonnegative momentum.  It does not assert uniqueness of general weak
solutions.  Every solution in this class obeys the same stability estimate.

\end{remark}

\begin{remark}\label{comparisonremark}
The same kernel argument applies to the periodic Camassa--Holm equation
\[
 m_t+um_x+2u_xm=0,\qquad m=u-u_{xx}.
\]
For smooth periodic CH solutions, the squared $H^1$ norm is conserved:
\[
 \|u(t)\|_{H^1(\mathbb T)}^2
 =\int_{\mathbb T}\bigl(u^2(t,x)+u^2_x(t,x) \bigr)\,dx
 =\|u_0\|_{H^1(\mathbb T)}^2.
\]
The same identity holds for conservative weak CH solutions. Thus the conserved quadratic quantity used here is the squared $H^1$ norm, whereas the DP argument uses $\|u\|_X^2$.
If $u\in Y_+$ and $q$ maximizes $u$, then
\[
 \|u- M_{u}G(\cdot-q)\|_{H^1(\mathbb T)}^2
 \leq \|G\|_{H^1(\mathbb T)}^2 M_{u}^2 - \int_{\mathbb T}(u^2+u_x^2)\,dx.
\]
The right-hand side is nonnegative by the energy inequality
\[
 \int_{\mathbb T}(u^2+u_x^2)\,dx\leq \|G\|_{H^1(\mathbb T)}^2 M_{u}^2.
\]
For $M_{u}>0$, equality holds precisely when $m= M_{u} \delta_q$; if $ M_{u}=0$,
then $u=0$. For periodic CH solutions that preserve nonnegative momentum,
the momentum mass, and the $H^1$ energy, the preceding inequality
yields orbital stability by the same mass comparison argument used above.
This provides a comparison with the known CH stability theory \cite{Lenells}.

More generally, for the periodic $b$-family, the momentum mass is conserved
but the $H^1$ energy has derivative
\[
 \dfrac{d}{dt}\int_{\mathbb T}(u^2+u_x^2)\,dx
 =(2-b)\int_{\mathbb T}u_x^3\,dx;
\]
hence this version works directly only for CH ($b=2$), while DP ($b=3$) uses
the different quadratic invariant $E_2$ of this paper.
\end{remark}

\subsection{Challenges for periodic DP peakons.}\label{subsec:peakonstability}
In the study of peakon stability, a direct approach based on conservation laws was developed by Constantin and Strauss
for the Camassa--Holm equation \cite{ConstantinStrauss} through a direct use of the
conservation laws.  For the line profile $\varphi(x)=e^{-|x|}$, they expand
the conserved energy $F_2(u)=\int_{\mathbb R}(u^2+u_x^2)\,dx$ around a
translate of $c\varphi$ and obtain
\[
 \|u-c\varphi(\cdot-\xi)\|_{H^1(\mathbb R)}^2
 =F_2(u)-F_2(c\varphi)+4c\bigl(c-u(\xi)\bigr).
\]
Thus the distance to a translate of the peakon is controlled by the
energy difference and the value of $u$ at the translation point.  Choosing that point to be a maximum of $u$, they introduce $g=u-u_x$ to the left of a maximum point and $g=u+u_x$ to its
right.  Their integral identities for $ \int g^2 dx $ and $ \int u g^2 dx $ give
\[
 F_3(u)\leq (\max_{\mathbb R}u)F_2(u)-\dfrac23(\max_{\mathbb R}u)^3,
 \qquad F_3(u)=\int_{\mathbb R}(u^3+uu_x^2)\,dx.
\]
The two conserved quantities then control $\max_{\mathbb R}u-c$ through a cubic polynomial
which has a double root at the peakon height when the invariants take
their peakon values.  A variational proof of CH peakon
stability was given in \cite{ConstantinMolinet}. Lenells
\cite{LenellsPeriodic,Lenells} proved orbital stability of periodic CH
peakons in $H^1(\mathbb T)$ and gave a variational characterization in
terms of constrained energy minimization. These results concern the CH
equation and its conserved $H^1$ energy.

For the DP equation, it is worth mentioning that \cite{LinLiu} extended this approach to peakons on the line.  Since the DP quadratic invariant induces a norm equivalent to the $L^2$ norm rather than the $H^1$ norm, they work with
$v=(4-\partial_x^2)^{-1}u$.  Their energy expansion reduces the orbital
distance to the difference between $\max v$ and the smoothed peakon height
$\dfrac{c}{6}$.  On each increasing or decreasing interval of $v$, they construct
\[
 g=2v+v_{xx}\mp3v_x,
 \qquad h=-v_{xx}\mp6v_x+16v,
\]
where the minus sign is used on increasing intervals.  Integral identities
for $\int g^2$ and $\int hg^2$ relate the local extrema of $v$ to the
quadratic invariant and the cubic invariant
$E_3(u)=\int_{\mathbb R}u^3\,dx$.  Nonnegative momentum gives
$h\leq18\max v$, and a cubic polynomial estimate controls the maximum of
$v$.  Combining this estimate with the energy expansion proves orbital
stability.

For smooth periodic DP waves, Geyer and Pelinovsky
\cite{GeyerPelinovsky} used the period function and the spectrum of the
Hessian along fixed period families to derive an energy criterion for
co-periodic spectral stability. Their Theorem~1.5 applies to smooth
profiles strictly below the wave speed. They verified the criterion
analytically near the constant wave boundary and numerically along the
families considered. Their analysis does not establish stability of the
limiting periodic peakon, because passage to this boundary is singular.
Indeed, if $\varphi $ is a smooth traveling wave profile of speed $c$, their
Hessian on periodic $L^2$ is
\[
 c- \varphi -3c(4-\partial_x^2)^{-1},\qquad c-  \varphi >0.
\]
As the smooth profiles approach the peakon, the positive lower bound of
$c- \varphi $ tends to zero, and at the limiting crest $ \varphi =c$.
Since $(4-\partial_x^2)^{-1}$ is compact on periodic $L^2$, zero belongs
to the essential spectrum of the limiting Hessian. Thus the spectral
separation available for a fixed smooth wave does not persist at the
peakon. In particular, convergence of the profiles alone does not provide
uniform coercivity estimates or a uniform admissible perturbation size
with which to pass a smooth wave stability estimate to the limit.

Two features of the periodic DP problem require a different stability
argument. First, the CH energy $F_2$ is not conserved by the DP flow,
so the $H^1$ distance estimate based on conservation of $F_2$ does
not carry over. Second, the vanishing of the Lin--Liu auxiliary
function relies on the particular form of the resolvent profile on
the line. For the normalized peakon $\varphi(x)=e^{-|x|}$, one has
\[
v_\varphi(x)=(4-\partial_x^2)^{-1}\varphi(x)
=\frac13e^{-|x|}-\frac16e^{-2|x|}.
\]
Since $e^{-x}$ and $e^{-2x}$ lie in the kernel of
$(\partial_x+1)(\partial_x+2)$, it follows that
\[
(\partial_x^2+3\partial_x+2)v_\varphi=0
\qquad \text{on }(0,\infty).
\]
The corresponding identity on $(-\infty,0)$ follows by reflection,
with the sign of the first-order term reversed.  Between successive crests, the periodic resolvent profile contains both growing and decaying exponential terms, so applying the same differential operators gives a nonzero result.

On the left half-line, the same identity holds with the sign of the
first-order term reversed. For the periodic peakon, the smoothed profile
is a multiple of $H=(G-G_2)/3$, where $G_2$ is the periodic Green function
of $4-\partial_x^2$. On each half-period, $H$ contains both growing and
decaying exponential terms, so the corresponding differential operator
does not annihilate it. The smoothed periodic profile also has a strictly
positive minimum. When the integration by parts is carried out over a
half-period, the identities retain terms involving this minimum.
Adapting the Lin--Liu argument would therefore require new auxiliary
functions and a sharp inequality with equality at the periodic peakon.
Lenells' variational proof \cite{Lenells} characterizes the periodic CH
peakon as a constrained minimizer of the conserved $H^1$ energy. The
DP flow has a different quadratic invariant, which defines a norm
equivalent to $L^2$. A corresponding variational proof for DP would
require a constrained minimization problem built from its own conserved
quantities, a characterization of the minimizers, and an estimate
controlling the distance to their translation orbit in $X$.

The stability results for CH peakons and for DP peakons on the line
leave open the orbital stability of periodic DP peakons. The spectral
stability of smooth periodic DP waves also leaves this question open
because the limit to a peaked profile is singular. We prove nonlinear
orbital stability of periodic DP peakons in a norm equivalent to
$L^2(\mathbb T)$ for global weak solutions with nonnegative momentum.
The proof uses the conserved momentum mass to choose the amplitude of
a comparison peakon and a quadratic energy inequality to control the
distance to its translation orbit.

\subsection{Approach.}\label{subsec:methods}

The stability estimate uses the nonnegativity of the momentum.
For a smooth solution, the characteristic flow $\phi$ satisfies
\[
 \partial_t\phi(t,x)=u(t,\phi(t,x)),\qquad \phi(0,x)=x.
\]
Along this flow, the DP momentum equation gives
\[
 m(t,\phi(t,x))\bigl(\partial_x\phi(t,x)\bigr)^3=m_0(x),
 \qquad m_0=(1-\partial_x^2)u_0.
\]
Since $\partial_x\phi(t,x)>0$, the sign of the momentum is preserved.
For weak solutions, preservation of nonnegative momentum follows
by approximation, since nonnegativity passes to the distributional
limit.

  To prove orbital stability, we bound the quadratic energy by the
momentum mass times the maximum of  a periodic peakon with the same momentum mass and place its
crest at a point where the smoothed profile is maximal. The product
in the energy bound also enters the cross term in the squared
$X$-distance to this peakon. The expansion therefore bounds that
distance squared by the difference between the quadratic energies
of the comparison peakon and the solution. Conservation of momentum
mass and quadratic energy makes this bound uniform in time. Finally,
we control the distance to the prescribed peakon orbit using the
difference between the initial and  peakons' momentum masses.

\smallskip
\noindent\textup{(i)} \textbf{Energy bound.}
Let $u\in Y_+$ and set
\[
 m=(1-\partial_x^2)u,\qquad
 v=(4-\partial_x^2)^{-1}u,\qquad
 M_u=E_1(u)=\int_{\mathbb T}dm.
\]
Choose $q\in\mathbb T$ such that $v(q)=\max_{\mathbb T}v$.
Since $m$ is a nonnegative measure, we have
\[
 E_2(u)=\int_{\mathbb T}v\,dm
 \leq M_uv(q).
\]

\smallskip
\noindent\textup{(ii)} \textbf{Distance to a peakon of the same momentum mass.}
 $M_uG(\cdot-q)$ has momentum mass $M_u$ and is centered
at a maximum point of $v$. By self-adjointness and the identity
$(1-\partial_x^2)G(\cdot-q)=\delta_q$, the inner product associated
with \eqref{Xnorm} satisfies
\[
 \langle u,G(\cdot-q)\rangle_X
 =\langle\delta_q,v\rangle=v(q).
\]
Using $E_2(u)=\|u\|_X^2$ and translation invariance of the $X$ norm,
we obtain
\[
 \begin{aligned}
 \|u-M_uG(\cdot-q)\|_X^2
 &=E_2(u)+M_u^2\|G\|_X^2-2M_uv(q)\\
 &\leq M_u^2\|G\|_X^2-E_2(u).
 \end{aligned}
\]
Thus
\[
  D(u):=M_u^2\|G\|_X^2-E_2(u) 
\]
is nonnegative on $Y_+$. It vanishes on the peakon orbit
$\mathcal O_c$, since $c\phi=(c/G(0))G$ in \eqref{periodicpeakon}
and $\int_{\mathbb T}G\,dx=1$. Along a weak solution, conservation of
$E_1$ and $E_2$ gives $M_{u(t)}=M_{u_0}$ and
$D(u(t))=D(u_0):=D_0$. Hence
\[
 \|u(t)-M_{u_0}G(\cdot-q(t))\|_X^2\leq D_0,
\]
where $q(t)$ is any maximum point of $v(t,\cdot)$.

\smallskip
\noindent\textup{(iii)} \textbf{Distance to the prescribed peakon orbit.}
Set $M_c=c/G(0)$. Since the momentum mass equals the spatial integral,
for every $a\in\mathbb T$ we have
\[
 |M_{u_0}-M_c|
 =\left|\int_{\mathbb T}
          \bigl(u_0-c\phi(\cdot-a)\bigr)\,dx\right|
 \leq 2\|u_0-c\phi(\cdot-a)\|_X.
\]
Here we used $|\mathbb T|=1$ and $\|f\|_{L^2}\leq 2\|f\|_X$.
If $\operatorname{dist}_X(u_0,\mathcal O_c)\leq\delta$, taking
the infimum over $a$ gives $|M_{u_0}-M_c|\leq 2\delta$.
Comparing the two peakons at the same center then yields
\[
 \begin{aligned}
 \operatorname{dist}_X(u(t),\mathcal O_c)
 &\leq \|u(t)-c\phi(\cdot-q(t))\|_X\\
 &\leq \sqrt{D_0}
       +\|G\|_X|M_{u_0}-M_c|\\
 &\leq \sqrt{D_0}+2\|G\|_X\delta,
 \qquad t\geq0.
 \end{aligned}
\]
Finally,
\[
 \bigl|\|u_0\|_X-M_c\|G\|_X\bigr|\leq\delta
\]
by the reverse triangle inequality and translation invariance.
Together with the mass estimate, this implies
$D_0\leq C_c\delta$ for $0<\delta\leq1$, where
$C_c$ depends only on the prescribed peakon and the fixed kernel.
The resulting bound is uniform in time and tends to zero with
$\delta$, proving orbital stability.

The remainder of the paper is organized as follows. Section~\ref{sec:preliminaries} recalls the kernel identities and
the global existence theory for weak solutions with nonnegative
momentum. Section~\ref{sec:stability} establishes the energy
inequality and the quantitative orbital stability estimates, then
uses them to prove Theorem~\ref{mainstabilitysummary} and
Corollary~\ref{h1orbitalstability}.
Section~\ref{sec:discussion} discusses stability questions involving
shocks, signed momentum, periodic multipeakons, and the peaked limit
of smooth periodic waves.

\section{Preliminaries}\label{sec:preliminaries}

In this section, we collect the identities and existence results needed for the stability proof. We first establish the properties of the periodic Green functions and the associated inner product in $X$. We then specify the class of weak solutions and verify conservation of $E_1$ and $E_2$, together with global existence for initial data in $Y_+$.

With the convention $\widehat f_k=\int_0^1f(x)e^{-2\pi ikx}\,dx$,
the Fourier expansion is
\begin{equation*}
 G(x)=\sum_{k\in\mathbb Z}
 \dfrac{e^{2\pi ikx}}{1+(2\pi k)^2}.
\end{equation*}
For a finite measure $m$, its Fourier coefficients are denoted by
\[
 \widehat m_k=\int_{\mathbb T}e^{-2\pi ikx}\,dm(x).
\]

We record the periodic Green functions used in the stability proof.  For
$a>0$, let $G_a$ be the periodic Green function of
$a^2-\partial_x^2$:
\[
 G_a(x)=\dfrac{\cosh\left(a\left(x-\lfloor x\rfloor-\dfrac12\right)\right)}
{2a\sinh\left(\dfrac a2\right)}.
\]
Thus $G=G_1$ and $(4-\partial_x^2)^{-1}$ has kernel $G_2$.
For the norm in \eqref{Xnorm}, the Fourier multiplier is
$\dfrac{1+(2\pi k)^2}{4+(2\pi k)^2}$, consequently
\begin{equation}\label{Xequiv}
 \dfrac{1}{4}\|u\|_{L^2}^2\leq \|u\|_X^2
 \leq \|u\|_{L^2}^2.
\end{equation}

\subsection{Auxiliary identities.}

We first identify the kernel of $(4-\partial_x^2)^{-1}(1-\partial_x^2)^{-1}$ and locate its maximum. We also express $v(q)$ as an $X$ inner product; this identity will be used to expand the distance from $u$ to a translated peakon.

\begin{lemma}\label{kernelprop}
Let
\[
 H=(4-\partial_x^2)^{-1}G
 =\dfrac{1}{3}\bigl(G-G_2\bigr).
\]
Then $H>0$, $H$ is even and has a unique maximum at $0$ modulo $1$.
Moreover, for every real-valued $u\in L^2(\mathbb T)$ and
$v=(4-\partial_x^2)^{-1}u$,
\[
 v(q)=\langle u,G(\cdot-q)\rangle_X,
 \qquad \|G\|_X^2=H(0)=\dfrac{G(0)-G_2(0)}{3}.
\]
\end{lemma}

\begin{proof}
The scalar identity
\[
 \dfrac{1}{(1+\xi^2)(4+\xi^2)}
 =\dfrac{1}{3}\left(\dfrac{1}{1+\xi^2}-\dfrac{1}{4+\xi^2}\right)
\]
holds for every Fourier frequency $\xi=2\pi k$.  Consequently
\[
 (4-\partial_x^2)^{-1}(1-\partial_x^2)^{-1}
 =\dfrac{1}{3}\bigl((1-\partial_x^2)^{-1}-(4-\partial_x^2)^{-1}\bigr),
\]
which proves $H=\dfrac{1}{3}(G-G_2)$. Since $ G_a $ is even, then $ H $ is also even.   On $0\leq x\leq\dfrac{1}{2}$, this reads
\[
 H(x)=\dfrac{1}{3}\left(
 \dfrac{\cosh\left(\dfrac{1}{2}-x\right)}{2\sinh\left(\dfrac{1}{2}\right)}
 -\dfrac{\cosh(1-2x)}{4\sinh 1}\right).
\]
If $0<x<\dfrac{1}{2}$, put $t=\dfrac{1}{2}-x$, so that $1-2x=2t$.  Then
\[
 \begin{aligned}
 H'(x)
 &=\dfrac{1}{3}\left(-\dfrac{\sinh t}{2\sinh\left(\dfrac{1}{2}\right)}
       +\dfrac{\sinh(2t)}{2\sinh1}\right)\\
 &=\dfrac{\sinh t}{6\sinh\left(\dfrac{1}{2}\right)}
 \left(\dfrac{\cosh t}{\cosh\left(\dfrac{1}{2}\right)}-1\right),
 \end{aligned}
\]
where $\sinh(2t)=2\sinh t\cosh t$ and
$\sinh1=2\sinh\left(\dfrac{1}{2}\right)\cosh\left(\dfrac{1}{2}\right)$.  Since
$0<t<\dfrac{1}{2}$, the first factor is
positive and the factor in parentheses is negative.  Hence $H'(x)<0$.
Since $H$ is even and strictly decreasing on $(0,\frac{1}{2})$, so its unique maximum is $H(0)$.  At the antipodal point,
\[
 H\left(\dfrac{1}{2}\right)=\dfrac{1}{3}\left(
 \dfrac{1}{2\sinh\left(\dfrac{1}{2}\right)}-
 \dfrac{1}{4\sinh 1}\right)>0.
\]
Monotonicity then gives $H(x)\geq H\left(\dfrac{1}{2}\right)>0$ on $\mathbb T$.

Finally, by self-adjointness and the identity
$(1-\partial_x^2)G(\cdot-q)=\delta_q$,  we obtain
\[
 \begin{aligned}
 \langle u,G(\cdot-q)\rangle_X
 &=\left\langle (1-\partial_x^2)u,(4-\partial_x^2)^{-1}G(\cdot-q)\right\rangle\\
 &=\left\langle u,(1-\partial_x^2)(4-\partial_x^2)^{-1}G(\cdot-q)\right\rangle\\
 &=\left\langle u,(4-\partial_x^2)^{-1}\delta_q\right\rangle
 =\left[(4-\partial_x^2)^{-1}u\right](q)=v(q).
 \end{aligned}
\]
Putting $u=G(\cdot-q)$ in this formula yields
$\|G(\cdot-q)\|_X^2=[(4-\partial_x^2)^{-1}G(\cdot-q)](q)=H(0)$, independently of $q$.
This completes the proof of Lemma \ref{kernelprop}.
\end{proof}

\subsection{Weak solutions with nonnegative momentum}

\begin{definition}\label{weakclass}
Let $u_0\in Y_+$. A function
\[
 u\in C([0,\infty);X)\cap
 L^\infty_{\rm loc}([0,\infty);W^{1,\infty}(\mathbb T))
\]
is called a global weak solution of \eqref{DP} with initial value $u_0$ if
\[
 u(0)=u_0,\qquad u(t)\in Y_+\quad\text{for every }t\geq0,
\]
and, for every $\psi\in C_c^\infty([0,\infty)\times\mathbb T)$,
\begin{align*}
 &\int_0^\infty\!\!\int_{\mathbb T}
 \left[u\psi_t+\dfrac{1}{2}u^2\psi_x
 +\dfrac{3}{2}(1-\partial_x^2)^{-1}(u^2)\psi_x\right]dxdt\\
 &\qquad+\int_{\mathbb T}u_0(x)\psi(0,x)\,dx=0.
\end{align*}
Equivalently, $u$ satisfies
\[
 u_t+\dfrac{1}{2}\partial_x(u^2)
 +\dfrac{3}{2}\partial_x(1-\partial_x^2)^{-1}(u^2)=0
\]
in $\mathcal D'((0,\infty)\times\mathbb T)$ with $u(0)=u_0$ and
$u(t)\in Y_+$ for every $t\geq0$.
\end{definition}
For smooth solutions, the nonlocal formulation in Definition~\ref{weakclass} is equivalent to \eqref{DP}; when $m$ is a Radon measure, it avoids products of $m$ with a possibly discontinuous derivative $u_x$. To apply $E_1$ and $E_2$ in the stability argument, we first establish their conservation in this weak solution class. As shown in the following lemma, the nonlocal equation provides sufficient time regularity to justify differentiation of $E_2$ and the required integrations by parts.

\begin{lemma}\label{weakconservation}
Every solution in Definition~\ref{weakclass} belongs to
$W^{1,\infty}_{\rm loc}([0,\infty);L^2(\mathbb T))$ and conserves $E_1$
and $E_2$.
\end{lemma}

\begin{proof}
Fix $T>0$. Since $u\in L^\infty(0,T;W^{1,\infty})$, the nonlocal
equation gives $u_t\in L^\infty(0,T;L^2)$, hence
$u\in W^{1,\infty}(0,T;L^2)$. Testing the equation against the spatial
constant $1$ yields conservation of $E_1$.

Set $v=(4-\partial_x^2)^{-1}u$. Then
$v\in L^\infty(0,T;H^3)$ and $u=4v-v_{xx}$. The Hilbert space chain
rule and periodic integration by parts give, for almost every $t$,
\[
 \dfrac12\dfrac{d}{dt}E_2(u)
 =-\int_{\mathbb T}(v-v_{xx})uu_x\,dx
 +\dfrac32\int_{\mathbb T}v_xu^2\,dx.
\]
Here the integrations by parts are justified by $u^2\in H^1$ and
$v\in H^3$. Moreover,
\[
 \int_{\mathbb T}(v-v_{xx})uu_x\,dx
 =\dfrac12\int_{\mathbb T}(v_{xxx}-v_x)u^2\,dx
 =\dfrac32\int_{\mathbb T}v_xu^2\,dx,
\]
since $v_{xxx}-v_x=3v_x-u_x$ and
$\int_{\mathbb T}u_xu^2\,dx=0$. Thus $E_2'(u)=0$ almost everywhere.
Absolute continuity of the two conserved quantities proves the assertion
for every $t\geq0$.
\end{proof}

%We use the following global existence result {\color{green} due to Yin} \cite{Yin2004}.

\begin{lemma}[\cite{Yin2004}]\label{weakexistence}
For every $u_0\in Y_+$, there exists a global weak solution with initial value $u_0$ and nonnegative momentum in the sense of Definition~\ref{weakclass}.
\end{lemma}

Here the solution obtained in \cite{Yin2004} is taken in its continuous
$X$-valued representative. Indeed, its local $W^{1,\infty}$ bound and
the nonlocal equation give
$u\in W^{1,\infty}_{\rm loc}([0,\infty);L^2(\mathbb T))$.
Continuity in $X$ then extends nonnegativity of
$(1-\partial_x^2)u(t)$ from almost every $t$ to every $t\geq0$.

We also record the global strong solution result for nonnegative momentum \cite{Yin2004}.

\begin{lemma}\label{strongexistence}
Let $s>\dfrac32$ and $u_0\in H^s(\mathbb T)\cap Y_+$. Then
\eqref{DP} with initial value $u(0)=u_0$ admits a unique global strong solution
\[
u\in C([0,\infty);H^s(\mathbb T))
\cap C^1([0,\infty);H^{s-1}(\mathbb T)).
\]
Moreover, $u(t)\in Y_+$ for every $t\geq0$.
\end{lemma}

\begin{remark}
Theorem~\ref{mainstabilitysummary} also yields orbital stability for global strong solutions whose initial values belong to $H^s(\mathbb T)\cap Y_+$, where $s>\dfrac32$.
\end{remark}
\section{Proof of stability}\label{sec:stability}
In this section, we prove Theorem~\ref{mainstabilitysummary} by estimating the distance from a solution to the peakon orbit in terms of the conserved quantities $E_1$ and $E_2$. We first compare a profile with nonnegative momentum to a peakon having the same momentum mass, centered at a maximum of $(4-\partial_x^2)^{-1}u$. This choice allows us to control the cross term in the squared $X$ distance and obtain the estimate in the following lemma.

\begin{lemma}\label{energyinequality}
Let $u\in Y_+$ with $M_u>0$, and set
\[
  v=(4-\partial_x^2)^{-1}u.
\]
Let $q\in\mathbb T$ satisfy $v(q)=\max\limits_{x\in\mathbb T}v(x)$.
Then
\begin{equation}\label{orbitinequality}
 \|u- M_{u} G(\cdot-q)\|_X^2
 \leq \|G\|_X^2 M_{u}^2 -E_2(u).
\end{equation}
Moreover,
\[
 E_2(u)\leq \|G\|_X^2 M_{u}^2,
 \qquad
 E_2(u)=\|G\|_X^2 M_{u}^2
 \quad\Longleftrightarrow\quad m= M_{u}\delta_q.
\]
\end{lemma}

\begin{proof}
Since $u\in Y_+$, we have
\[
 \int_{\mathbb T}dm=E_1(u)= M_u >0.
\]
By Lemma~\ref{kernelprop},
\[
 v=(4-\partial_x^2)^{-1}u=H*m.
\]
Since $v(x)\leq v(q)$ for $x\in\mathbb T$, \eqref{intro-invariants} yields
\[
 E_2(u)=\int_{\mathbb T}v(x)\,dm(x)
 \leq v(q)\int_{\mathbb T}dm= M_{u}v(q).
\]
By \eqref{Xnorm} and Lemma~\ref{kernelprop},
\begin{align*}
 \|u- M_{u} G(\cdot-q)\|_X^2
 &=\|u\|_X^2+ M_{u}^2 \|G(\cdot-q)\|_X^2
   -2 M_{u}\langle u,G(\cdot-q)\rangle_X\\
 &=E_2(u)+\|G\|_X^2 M_{u}^2 -2 M_{u} v(q)\\
 &\leq \|G\|_X^2 M_{u}^2 -E_2(u),
\end{align*}
which proves \eqref{orbitinequality}.

Moreover, $H(x)\leq H(0)=\|G\|_X^2$ yields
\begin{align*}
 E_2(u)
 &=\int_{\mathbb T}\int_{\mathbb T}H(x-z)\,dm(z)\,dm(x)\\
 &\leq H(0)\left(\int_{\mathbb T}dm\right)^2
 =\|G\|_X^2 M_{u}^2.
\end{align*}
If $E_2(u)=\|G\|_X^2 M_{u}^2 $, then
\[
 \int_{\mathbb T}\int_{\mathbb T}
 [H(0)-H(x-z)]\,dm(z)\,dm(x)=0.
\]
If $a,b\in\operatorname{supp}m$ and $a\neq b$, then
$H(0)-H(a-b)>0$ by Lemma~\ref{kernelprop}. Hence we can choose disjoint neighborhoods $U$ of $a$ and $V$
of $b$, together with a constant $\eta> 0$, such that
\[
 H(0)-H(x-z)\geq\eta
 \quad\text{for all }(x,z)\in U\times V.
\]
Since $m(U)>0$ and $m(V)>0$, we have
\[
 0=\int_{\mathbb T}\int_{\mathbb T}
 [H(0)-H(x-z)]\,dm(z)\,dm(x)
 \geq\eta m(U)m(V)>0,
\]
a contradiction. Thus $\operatorname{supp}m=\{r\}$ for some
$r\in\mathbb T$, and hence $m= M_{u} \delta_r$. Since
$v= M_{u}H(\cdot-r)$ and $H(x)<H(0)$ for $x\neq0$ in $\mathbb T$,
we have $q=r$. Conversely, if $m= M_{u}\delta_q$, then
\[
 E_2(u)= M_{u}^2 H(0)=\|G\|_X^2 M_{u}^2.
\]
This completes the proof of Lemma \ref{energyinequality}.
\end{proof}

The preceding lemma compares $u$ with $ M_{u}G(\cdot-q)$, whereas the theorem concerns the prescribed peakon $c\phi$. We now use the initial $X$ distance to estimate the difference
between the amplitudes of the peakon and initial momentum  and use conservation of $E_1$ and $E_2$ to obtain a bound uniform in time. For the orbit $\mathcal O_c$ defined in \eqref{peakonorbit}, we write
\[
 \operatorname{dist}_X(u,\mathcal O_c)
 =\inf_{q\in\mathbb T}\|u-c\phi(\cdot-q)\|_X.
\]

\begin{lemma}\label{stabilitytheorem}
Let $c>0$. Let
$\mathcal O_c$ be defined by \eqref{peakonorbit}, then $\mathcal O_c$ is
orbitally stable in $X$ with respect to every global weak
solution with nonnegative momentum in Definition~\ref{weakclass}.  More precisely, if $u(0)=u_0$ and
\begin{equation}\label{initialdelta}
 \operatorname{dist}_X(u_0,\mathcal O_c)\leq\delta,
\end{equation}
then, for every $t\geq0$ and $q(t)\in\mathbb T$ with
\[
 v(t)=(4-\partial_x^2)^{-1}u(t),\qquad
 v(t,q(t))=\max_{x\in\mathbb T}v(t,x),
\]
\begin{equation}\label{quantstability}
 \|u(t)-c\phi(\cdot-q(t))\|_X
 \leq \left[\|G\|_X^2 M_{u_0}^2 -E_2(u_0)\right]^{\frac{1}{2}}
 +2\|G\|_X\,\delta,
\end{equation}
where
\begin{equation}\label{energybound}
 \begin{aligned}
 M_{u_0}^2 \|G\|_X^2-E_2(u_0)
 &\leq\|G\|_X^2\left| M_{u_0} -\dfrac{c}{G(0)}\right|
       \left(M_{u_0} +\dfrac{c}{G(0)}\right)
       +\delta\left(\dfrac{2c\|G\|_X}{G(0)}+\delta\right),\\
 \left| M_{u_0} -\dfrac{c}{G(0)}\right|&\leq2\delta.
 \end{aligned}
\end{equation}
In particular, the right-hand side of \eqref{quantstability} tends to zero
with $\delta$.
\end{lemma}

\begin{proof}
By continuity and compactness of $\mathbb T$, there exists $r_0\in\mathbb T$
such that
\[
 \|u_0-c\phi(\cdot-r_0)\|_X
 =\operatorname{dist}_X(u_0,\mathcal O_c)\leq\delta.
\]
Let $w_0=u_0-c\phi(\cdot-r_0)$. Since
$c\phi=\dfrac{c}{G(0)}G$ and $\int_{\mathbb T}G\,dx=1$,
\eqref{initialmass} and \eqref{Xequiv} give
\[
 \left |M_{u_0} -\dfrac{c}{G(0)}\right|
 =\left|\int_{\mathbb T}w_0\,dx\right|
 \leq\|w_0\|_{L^2(\mathbb T)}
 \leq2\|w_0\|_X\leq2\delta.
\]
Moreover, by \eqref{Xnorm} and translation invariance,
\begin{align*}
 \left|E_2(u_0)-\dfrac{c^2}{G(0)^2}\|G\|_X^2\right|
 &=\left|\|u_0\|_X^2-\|c\phi(\cdot-r_0)\|_X^2\right|\\
 &\leq\|w_0\|_X
 \bigl(\|u_0\|_X+\|c\phi(\cdot-r_0)\|_X\bigr)\\
 &\leq\delta\left(\dfrac{2c\|G\|_X}{G(0)}+\delta\right).
\end{align*}
It follows that
\begin{align*}
 \|G\|_X^2 M_{u_0}^2 -E_2(u_0)
 &=\|G\|_X^2\left( M_{u_0}^2 -\dfrac{c^2}{G(0)^2}\right)
   +\dfrac{c^2}{G(0)^2}\|G\|_X^2-E_2(u_0)\\
 &\leq\|G\|_X^2\left| M_{u_0} -\dfrac{c}{G(0)}\right|
       \left(M_{u_0} +\dfrac{c}{G(0)}\right)
       +\delta\left(\dfrac{2c\|G\|_X}{G(0)}+\delta\right),
\end{align*}
which proves \eqref{energybound}.

By Lemma~\ref{weakconservation} and \eqref{initialmass},
\[
M_{u(t)}=M_{u_0},\qquad E_2(u(t))=E_2(u_0),\qquad t\geq0.
\]
Fix $t\geq0$. Since $v(t)\in H^2(\mathbb T)\subset C(\mathbb T)$,
there exists $q(t)\in\mathbb T$ such that
$v(t,q(t))=\max_{x\in\mathbb T}v(t,x)$.
If $ M_{u(t)} >0$, Lemma~\ref{energyinequality} yields
\[
 \|u(t)- M_{u(t)} G(\cdot-q(t))\|_X
 \leq\left[\|G\|_X^2 M_{u_0}^2 -E_2(u_0)\right]^{\frac12}.
\]
If $ M_{u(t)} =0$, then $m(t)\in\mathcal M_+(\mathbb T)$ and
$\int_{\mathbb T}dm(t)=0$, so $m(t)=0$ and $u(t)=0$.
Thus the preceding estimate also holds when $ M_{u(t)}=0$.
Since
\[
 \| M_{u_0}G(\cdot-q(t))-c\phi(\cdot-q(t))\|_X
 =\left| M_{u_0} -\dfrac{c}{G(0)}\right|\|G\|_X
 \leq2\|G\|_X\delta,
\]
the triangle inequality gives \eqref{quantstability}.
Finally, \eqref{energybound} and
$M_{u_0}\leq\dfrac{c}{G(0)}+2\delta$ imply
\[
 0\leq\|G\|_X^2 M_{u_0}^2 -E_2(u_0)
 \leq\left[\dfrac{2c}{G(0)}
       \bigl(2\|G\|_X^2+\|G\|_X\bigr)\right]\delta
       +(4\|G\|_X^2+1)\delta^2.
\]
Hence the right-hand side of \eqref{quantstability} tends to zero as
$\delta\to0$, uniformly in $t\geq0$. This completes the proof of Lemma \ref{stabilitytheorem}.
\end{proof}

\begin{proof}[Proof of Theorem~\ref{mainstabilitysummary}]
Write $M=M_{u_0}$, $M_c=c/G(0)$. We use $\|G\|_X^2=H(0)$.
The conserved energy difference is $D_0=\|G\|_X^2 M^2-E_2(u_0)\geq0$.
Lemma~\ref{stabilitytheorem}, applied with
$\delta=\operatorname{dist}_X(u_0,\mathcal O_c)$, gives
\[
 \|u(t)-c\phi(\cdot-q(t))\|_X
 \leq D_0^{1/2}+2\|G\|_X\delta
\]
for all $t\geq0$ and for every choice of maximum point $q(t)$. Here
$D_0^{1/2}$ controls the distance to the equal-mass peakon
$MG(\cdot-q(t))$, by Lemmas~\ref{energyinequality} and
\ref{weakconservation}; the term $2\|G\|_X\delta$ bounds the correction
$\|G\|_X|M-M_c|$ to the prescribed peakon mass.

To make the dependence on $\delta$ explicit, \eqref{energybound} gives
$|M-M_c|\leq2\delta$, $M+M_c\leq2M_c+2\delta$, and
\begin{align*}
 D_0
 &\leq \|G\|_X^2|M-M_c|(M+M_c)+\delta(2M_c\|G\|_X+\delta)\\
 &\leq 2M_c(2\|G\|_X^2+\|G\|_X)\,\delta+(4\|G\|_X^2+1)\delta^2.
\end{align*}
Consequently,
\begin{equation}\label{explicitXstability}
 \sup_{t\geq0}\|u(t)-c\phi(\cdot-q(t))\|_X
 \leq \bigl[2M_c(2\|G\|_X^2+\|G\|_X)\,\delta+(4\|G\|_X^2+1)\delta^2\bigr]^{1/2}
       +2\|G\|_X\delta .
\end{equation}
For $0\leq\delta\leq1$ we have $\delta^2\leq\delta$ and
$\delta\leq\delta^{1/2}$. Thus one may take
\[
 C_c=\bigl[2M_c(2\|G\|_X^2+\|G\|_X)+4\|G\|_X^2+1\bigr]^{1/2}+2\|G\|_X
\] for the estimate above. This completes the proof of Theorem \ref {mainstabilitysummary}.
%In particular, for any prescribed tolerance $\varepsilon>0$, the
%strict bound $\sup_{t\geq0}\|u(t)-c\phi(\cdot-q(t))\|_X<\varepsilon$
%holds whenever $\delta<\min\{1,(\varepsilon/C_c)^2\}$.
\end{proof}

\subsection{Orbital stability in $H^1$.}

The difference in quadratic energy also controls the concentration of the momentum near
a maximum of the smoothed profile. The following estimate converts this
concentration bound into a distance in $H^1$.

\begin{lemma} \label{h1deficitlemma}
Let $u\in Y_+$, let $m=(1-\partial_x^2)u$, and suppose that
$M_u=E_1(u)>0$. Let $q$ be any maximum point of $v=H*m$ and recall that 
\[
 D(u)=M_u^2H(0)-E_2(u).
\]
Then $D(u)\geq0$, and there is a constant $C>0$, depending only on the
periodic kernels, such that
\begin{equation}\label{h1deficitbound}
 \|u-M_uG(\cdot-q)\|_{H^1(\mathbb T)}
 \leq C M_u^{1/2}D(u)^{1/4}.
\end{equation}
\end{lemma}

\begin{proof}
Write $M=M_u$ and $D=D(u)$. By Lemma~\ref{kernelprop}, $v=H*m$.
Since $m$ is nonnegative and $v(x)\leq v(q)$, we have
$E_2(u)=\int_{\mathbb T}v\,dm\leq Mv(q)$. Therefore
\begin{equation}\label{h1concentrationstart}
 D\geq M\bigl(MH(0)-v(q)\bigr)
   =M\int_{\mathbb T}\bigl[H(0)-H(q-y)\bigr]\,dm(y).
\end{equation}
Let $d$ be the geodesic distance on the unit circle. The Fourier
coefficients of $H=(4-\partial_x^2)^{-1}(1-\partial_x^2)^{-1}\delta_0$
are
\[
 a_k=\frac{1}{(1+4\pi^2k^2)(4+4\pi^2k^2)},\qquad k\in\mathbb Z.
\]
In particular, the Fourier series converges absolutely and $a_k>0$.
Keeping the terms $k=\pm1$ in the difference gives
\[
 H(0)-H(z)
 \geq 2a_1\bigl(1-\cos(2\pi z)\bigr)
 \geq 16a_1\,d(z,0)^2.
\]
For the last inequality, use
$\sin(\pi r)\geq2r$ for $0\leq r\leq1/2$ with $r=d(z,0)$.
Thus \eqref{h1concentrationstart} yields
\begin{equation}\label{h1momentbound}
 M\int_{\mathbb T}d(y,q)^2\,dm(y)\leq D/\beta,
 \qquad \beta=16a_1>0.
\end{equation}
In particular, $D\geq0$.

For $y\in\mathbb T$, write $G_y=G(\cdot-y)$. The identity
$(1-\partial_x^2)G_y=\delta_y$ implies
$\langle G_y,f\rangle_{H^1}=f(y)$ for $f\in H^1(\mathbb T)$, by
distributional integration by parts and the continuity of point
evaluation on $H^1(\mathbb T)$. It follows that
\[
 \|G_y-G_q\|_{H^1}^2
 =2\bigl[G(0)-G(y-q)\bigr]\leq 2L\,d(y,q),
 \qquad L=\|G'\|_{L^\infty(\mathbb T)}=\tfrac12.
\]
The last equality follows by differentiating the formula for $G$
on $(0,1)$. Since $u-MG_q=\int_{\mathbb T}(G_y-G_q)\,dm(y)$
as an $H^1$-valued integral, the triangle inequality and
Cauchy--Schwarz with respect to $m$ give
\begin{align*}
 \|u-MG_q\|_{H^1}^2
 &\leq M\int_{\mathbb T}\|G_y-G_q\|_{H^1}^2\,dm(y)\\
 &\leq 2LM\left(M\int_{\mathbb T}d(y,q)^2\,dm(y)\right)^{1/2}\\
 &\leq 2L\beta^{-1/2}M D^{1/2}.
\end{align*}
Here the second line uses Cauchy--Schwarz once more, and the last line
uses \eqref{h1momentbound}. Taking square roots proves
\eqref{h1deficitbound}.
\end{proof}

\begin{proof}[Proof of Corollary~\ref{h1orbitalstability}]
Let $M=M_{u_0}$, $M_c=c/G(0)$, and
$D_0=M^2H(0)-E_2(u_0)$. Since $\|G\|_X^2=H(0)$, the bounds
in \eqref{energybound} give
\begin{align*}
 |M-M_c|&\leq2\delta,\\
 0\leq D_0
 &\leq H(0)|M-M_c|(M+M_c)
       +\delta(2M_c\|G\|_X+\delta).
\end{align*}
Choose $\delta_c\leq\min\{1,M_c/4\}$. Then $M_c/2\leq M\leq3M_c/2$
and $D_0\leq C_c\delta$. By Lemma~\ref{weakconservation}, both
$M_{u(t)}=M$ and $D(u(t))=D_0$ hold for all $t\geq0$.
Applying Lemma~\ref{h1deficitlemma} at any maximum point $q(t)$ of
$v(t)$ and using $c\phi=M_cG$, we obtain
\begin{align*}
 \|u(t)-c\phi(\cdot-q(t))\|_{H^1}
 &\leq \|u(t)-MG(\cdot-q(t))\|_{H^1}
       +|M-M_c|\,\|G\|_{H^1}\\
 &\leq C M^{1/2}D_0^{1/4}+2\delta\|G\|_{H^1}\\
 &\leq C_c\delta^{1/4}.
\end{align*}
The bound is uniform in $t$ and holds for every such choice of $q(t)$.
\end{proof}

\section{Discussion}\label{sec:discussion}
In this section, we discuss related stability problems. We first consider perturbations with signed momentum, for which the estimate used in Section~\ref{sec:stability} is no longer available in the same form. We then explain why the single peakon estimate does not establish stability of a prescribed periodic multipeakon trajectory or of a smooth periodic wave approaching the peaked limit. Finally, we discuss discontinuous entropy solutions, for which the conservation laws used above are no longer available in the same form.

\paragraph{1. Perturbations with signed momentum.}
The sign assumption enters precisely through the estimate
$E_2(u)\leq M_{u} \max_{\mathbb T}v$. To see what is lost, write the Jordan decomposition as $m=m^+-m^-$. If $ M_{u} >0$ and $q$ maximizes $v$, then
\[
 \begin{aligned}
 E_2(u)
 &=\int_{\mathbb T}v\,dm^+-\int_{\mathbb T}v\,dm^-\\
 &\leq M_{u} v(q)+\left(\int_{\mathbb T}dm^-\right)
       \bigl(\max_{\mathbb T}v-\min_{\mathbb T}v\bigr).
 \end{aligned}
\]
Consequently, the same energy expansion gives only
\[
 \begin{aligned}
 \|u- M_{u}G(\cdot-q)\|_X^2
 &\leq \|G\|_X^2 M_{u}^2 -E_2(u)\\
 &\quad+2\left(\int_{\mathbb T}dm^-\right)
       \bigl(\max_{\mathbb T}v-\min_{\mathbb T}v\bigr).
 \end{aligned}
\]
The oscillation of $v$ is bounded by a constant times $\|u\|_X$, since $(4-\partial_x^2)^{-1}$ maps $L^2(\mathbb T)$ continuously into $H^2(\mathbb T)$. The additional term therefore requires control of $\int_{\mathbb T}dm^-(t)$ throughout the evolution. Such control does not follow from smallness of the initial perturbation in $X$: the map $u\mapsto u-u_{xx}$ is not bounded from $L^2$ into finite measures. Nor is the negative momentum mass a conserved quantity. Indeed, for smooth solutions, let $\varphi_t(t,x)=u(t,\varphi(t,x))$ with $\varphi(0,x)=x$. The characteristic identity $m(t,\varphi)\varphi_x^3=m_0$ gives
\[
 \int_{\mathbb T}dm^-(t)
 =\int_{\mathbb T}\dfrac{m_0^-(x)}{\varphi_x(t,x)^2}\,dx,
\]
where $m_0^-$ is the negative part of the initial momentum density. A uniform bound would thus require additional information on compression of the characteristic flow. The present conservation laws supply no such estimate. After wave breaking, one must also specify a continuation for which the relevant momentum and energy estimates remain valid.

\paragraph{2. Periodic multipeakon dynamics.}
The main theorem allows a single peakon to be perturbed by a positive multipeakon profile. Stability of a prescribed multipeakon trajectory requires a different estimate. In the present normalization, the classical multipeakon reduction \cite{DHH} reads
\[
 u(t,x)=\sum_{j=1}^Np_j(t)G(x-q_j(t)),\qquad
 m(t)=\sum_{j=1}^Np_j(t)\delta_{q_j(t)},
\]
with
\begin{equation*}
 \dot q_i=\sum_{j=1}^Np_jG(q_i-q_j),\qquad
 \dot p_i=-2p_i\sum_{j=1}^Np_jG'(q_i-q_j).
\end{equation*}
Here $q_i\in\mathbb T$ is the position of the $i$th peak, $p_i>0$ is its momentum weight, and $G'(0)=0$ denotes the arithmetic mean of the one-sided limits. For distinct initial positions and positive weights, $ \sum_jp_j(t)=M_{u(t)}=M_{u_0} $ is conserved and
\[
 \|u_x(t)\|_{L^\infty}\leq M_{u_0} \|G'\|_{L^\infty}.
\]
The characteristic flow is therefore bi-Lipschitz on every finite time interval. Thus distinct peaks do not collide in finite time, and the positive multipeakon solution extends globally. It is a global weak solution in the sense of Definition~\ref{weakclass} and conserves $E_2$ by Lemma~\ref{weakconservation}.

The single peakon estimate does not give stability of a prescribed multipeakon, because its right hand side does not vanish at that multipeakon. For a positive multipeakon with at least two distinct peaks,
\[
 \|G\|_X^2 M_{u}^2 -E_2(u)
 =\sum_{i,j=1}^Np_ip_j
       \bigl(H(0)-H(q_i-q_j)\bigr)>0.
\]
Hence the bound obtained from $\|G\|_X^2 M_{u}^2 -E_2(u)$ remains strictly positive even when the perturbation is zero. It therefore does not control the distance to the prescribed multipeakon trajectory in terms of the initial perturbation. Moreover, $ M_{u}$ and $E_2$ alone do not determine the individual weights and relative positions. A proof of multipeakon stability would require a conserved functional, or a suitable family of estimates, that attains an extremum on the reference family, together with an inequality controlling the distance to that family by the difference from the extremal value. Uniform in time control must also account for the evolution of relative phases. On a fixed circle the successive gaps sum to one, so they cannot all grow as in a train of separating waves on the line. The present argument provides neither an estimate for the distance to the multipeakon family nor control of these phase errors.

\paragraph{3. The peaked limit of smooth periodic waves.}
Another connection concerns smooth periodic traveling waves approaching
a peakon. Suppose that, at fixed period, a family of smooth profiles
$\phi_\varepsilon$ converges to $c\phi$ in $X$.
Let $\mathcal O_{\phi_\varepsilon}$ denote the translation orbit of $\phi_\varepsilon$. Translation invariance and the triangle inequality yield
\[
 \operatorname{dist}_X(u(t),\mathcal O_{\phi_\varepsilon})
 \leq\operatorname{dist}_X(u(t),\mathcal O_c)
      +\|\phi_\varepsilon-c\phi\|_X.
\]
For solutions in the class of Definition~\ref{weakclass}, our theorem therefore gives proximity to the smooth wave orbit up to an error that tends to zero in the peaked limit. For fixed $\varepsilon$, however, this error does not tend to zero with the perturbation of $\phi_\varepsilon$, so the estimate does not prove orbital stability of that smooth wave.

Conversely, separate stability theorems for the smooth waves do not justify passage to the peakon limit unless their constants are uniform. For example, an argument based on the second variation of a constrained conserved functional would require a positive lower bound, independent of $\varepsilon$, on the corresponding quadratic form after removing the translation direction and imposing the constraints. If that lower bound tends to zero, the admissible perturbation size may also tend to zero. Convergence $\phi_\varepsilon\to c\phi$ in $X$ alone provides no such lower bound. Proving such a uniform lower bound in a common solution class is therefore an additional problem; the theorem proved here treats the limiting peakon directly.

\paragraph{ 4. Shock waves and their stability.}
A more substantial change of solution class arises when discontinuities
are admitted. For smooth solutions, the $b$-family has the nonlocal form
\[
 u_t+uu_x+\partial_x(1-\partial_x^2)^{-1}
 \left(\dfrac b2u^2+\dfrac{3-b}{2}u_x^2\right)=0.
\]
The term involving $u_x^2$ vanishes for $b = 3$, so the nonlocal
formulation of the DP equation extends to bounded
discontinuous velocities. In contrast,
the standard finite energy CH class consists of spatially continuous
velocities. The entropy theory and explicit shock dynamics for DP have
been studied in \cite{CK2006,CK2007,ELY,LundmarkShock,CocliteKarlsen}.
For $c>0$, the decaying shock solutions on the line and on the circle
are denoted by $\chi_c$, with the domain indicated in each case
\cite{LundmarkShock,ELY}.
\begin{equation}\label{discussion-shocks}
 \begin{aligned}
 \chi_c(t,x)&=-\dfrac{\operatorname{sgn}(x)e^{-|x|}}{t+c}
 &&\text{on }\mathbb R,\\
 \chi_c(t,x)&=\dfrac{\sinh\left(x-\lfloor x\rfloor-\frac12\right)}
 {t\cosh\left(\frac12\right)+c\sinh\left(\frac12\right)}
 &&\text{on }\mathbb T\setminus\{0\}.
 \end{aligned}
\end{equation}
For the periodic solution we take $\chi_c(t,0)=0$.
Both have a downward jump at the origin. They are time dependent
solutions with decaying amplitude, rather than traveling waves of fixed
shape and amplitude. They also lie outside the class of solutions with nonnegative momentum:
for example, on $\mathbb T$,
\begin{equation*}
   (1-\partial_x^2)\chi_c(t,\cdot)
 =\dfrac{2\sinh\left(\frac12\right)\delta_0'}
 {t\cosh\left(\frac12\right)+c\sinh\left(\frac12\right)},
\end{equation*}
where $\delta_0'$ denotes the distributional derivative of $\delta_0$, which is not a Radon measure. Their quadratic energy decays like
$t^{-2}$ as $t\rightarrow\infty$. Thus $E_2$ is not conserved for these solutions, and the argument of Section~\ref{sec:stability} does not apply.

The stability of these shock families under general
entropy perturbations, for instance bounded $BV$ perturbations measured
in $L^1$, requires additional estimates. Such a theory must account for the displacement of the jump
as well as perturbations of the smooth parts. Since the nonlocal pressure
is continuous across a jump, the Rankine--Hugoniot condition reads
\[
 \dot q(t)=\dfrac{u(t,q(t)-)+u(t,q(t)+)}2.
\]
The linearized bulk equation must therefore be coupled to the
linearized jump condition. Translation of a discontinuous profile has
a distributional first variation, so a linearization on a fixed $L^2$
space does not by itself describe the phase perturbation.

The decay of the reference solution requires a further distinction.
Uniform closeness to a translated decaying shock is weaker than
stability of its rescaled shape. Set $a=c$ on $\mathbb R$ and
$a=c\tanh\left(\frac12\right)$ on $\mathbb T$. The variables
\[
 s=\log\left(\dfrac{t+a}{a}\right),\qquad W(s,x)=(t+a)u(t,x)
\]
make the profiles in \eqref{discussion-shocks} stationary in the
rescaled equation. Spectral analysis of the rescaled equation requires an operator domain incorporating the transmission conditions at the jump. On the circle, convergence
of the rescaled solution to the displayed shock also requires zero
mean: a nonzero conserved mean grows after multiplication by $t+a$.
Finite time continuous dependence in the entropy theory
\cite{CK2006,CK2007,CocliteKarlsen} does not yield an estimate uniform
for all positive times or convergence of the rescaled shape. Establishing
such estimates under general PDE perturbations remains distinct from
studying stability within a family of solutions consisting of finitely many peaks and shocks.

\par\medskip
\vskip 0.1cm

\noindent\textbf{Acknowledgements.} The work of  Luo is partially supported by NNSF of China, grant 12471233. The work of  Yin is partially supported by NNSF of China, grant 12571261.
\

\par\medskip
\noindent\textbf{Data availability statement.} Data sharing is not applicable to this article as no datasets were generated or analysed during the current study.

\noindent\textbf{Conflict of interest.} On behalf of all authors, the corresponding author states that there are no competing interests. All authors read and approved the final manuscript.

\bigskip
\noindent\begin{minipage}[t]{0.48\textwidth}
\small\raggedright
YUE LIU\\
University of Texas at Arlington\\
Department of Mathematics\\
Arlington, TX 76019, USA\\
E-mail: \href{mailto:yliu@uta.edu}{yliu@uta.edu}
\end{minipage}\hfill
\begin{minipage}[t]{0.48\textwidth}
\small\raggedright
WEI LUO\\
Sun Yat-sen University\\
Department of Mathematics\\
Guangzhou, 510275, China\\
E-mail: \href{mailto:luow23@mail.sysu.edu.cn}{luow23@mail.sysu.edu.cn}
\end{minipage}

\bigskip
\noindent\begin{minipage}[t]{0.48\textwidth}
\small\raggedright
JUN WANG \\
Sun Yat-sen University\\
Department of Mathematics\\
Guangzhou, 510275, China\\
E-mail: \href{mailto:wangj937@mail2.sysu.edu.cn}{wangj937@mail2.sysu.edu.cn}
\end{minipage}\hfill
\begin{minipage}[t]{0.48\textwidth}
\small\raggedright
ZHAOYANG YIN\\
Shenzhen Campus of Sun Yat-sen University\\
School of Science\\
Shenzhen, 518107, China\\
E-mail: \href{mailto:mcsyzy@mail.sysu.edu.cn}{mcsyzy@mail.sysu.edu.cn}

\end{minipage}
\end{document}